\documentclass[oneside,11pt]{amsart}
\usepackage{hyperref,graphicx,color}
\usepackage[margin=1.5in]{geometry}
\newcommand{\quot}[1]{
\begin{quotation}
\small#1
\end{quotation}
}

\definecolor{links}{rgb}{0.3515625, 0.4804688, 0.6484375}
\hypersetup{
colorlinks = true,
linkcolor = links,
citecolor = links
}
\begin{document}
\title{The Deterioration of Mathematics by Artificial Intelligence}
\author{Jason Polak}
\email{jpolak (at) jpolak (dot) org}
\date{\noindent\today}
\begin{abstract}
We highlight several serious problems that occur with the use of AI in mathematics, and why the only option for the mathematics community, both for pragmatic and for moral reasons, is to be completely against artificial intelligence. No exceptions.
\end{abstract}
\maketitle
\section{The problem}
\noindent We have recently seen an explosion in the uses of the Large Language Model (LLM) in mathematics, often combined with the proof assistant LEAN. Naturally, the focus is on the many recent results obtained by using these methods, such as the purported proof of the Generalized Riemann Hypothesis, extracted by Levent Alp\"oge using AI~\cite{Castelvecchi2023}.

The reactions of mathematicians has varied greatly. On the one hand, there are those who encourage the use of AI in mathematics, and who want to generate more results as fast as possible. On the opposite end of the spectrum, there is the Association for Human Mathematics, who advocate caution and sometimes avoidance of AI entirely. They've said in response to the work on the Riemman hypothesis, that~\cite{HumanMathematics2026}
\quot{[W]e urge mathematicians to build a future where our research is free from dependence on AI models and their corporate owners.}
Another organization, \textbackslash begin\{proof\}, which is incidentally hard to type into LaTeX, is even more stringent, committing to only doing AI-free mathematics. They have said that, ``even if AI were to become infallible, we would still find it safer that someone keeps an exclusive contact with an unmediated mathematical practice. We believe, moreover, that it would be sound, for the sake of cultural continuity, that some younger mathematicians preserve such a contact.''~\cite{Prooffj14}

Thus we have a divide or fracturing of mathematicians into two groups: those who care mostly about obtaining results and expanding knowledge by any means necessary, and those who primarily care about the process of how we do mathematics. The latter prefers the nurturing of a healthy community of people who want to get into the subject.

This rapid transformation of mathematics has discouraged young people from entering the field. In a recent survey of 268~young mathematicians, most of whom were graduate students, it was asked: ``Concretely, has the probability of you continuing in academic math after your PhD/postdoc increased or decreased over the last couple of months?'' About 69.9\% of people said this probability decreased. Also in this survey, 54.4\% said that they disliked using AI in their research, and 76.5\% of them said they were less motivated to work on research~\cite{Brandenberger2026} as a result of AI.

No wonder. With senior mathematicians rabidly grabbing at AI results, it leaves very little opportunity for junior researchers to contribute anything to advance the field. Some have then said that the emphasis should shift to digesting AI-assisted math and explaining it. But, from this survey and from common sense, many find this industrial production of mathematics to be unexciting and soulless. In one recent article I wrote online, a mathematics student said about continuing in mathematics:
\quot{I've pretty much decided against it. Which is making me extremely depressed.}
That makes sense. Personally, I can say that one of the greatest joys I've had when I was a practicing mathematician were those moments when I or a colleague were stuck on something. And then there was a beautiful air of mystery that could only be solved by thinking or asking others. I believe this social learning process is part of the fundamental social fabric of the mathematics community, and we've offloaded that process to a machine. Now students and professors can simply just ask an AI chatbot instead of consulting each other. Due to human nature, they often will. The very lack of such a mechanical resource was what part of what made mathematics magical.

Even so, it's not surprising that many senior mathematicians have taken to AI. If you've been working on an unsolved problem for decades and have understood its difficulties on a deep level, it must be very tempting to make a few final breakthroughs with a cup of coffee, an LLM or two, and LEAN. Why not? But I wonder, are the results worth it?

Senior mathematicians have shown some worry that young undergrads will be scared away from the field. In a guest post on Terence Tao's blog, one math professor Jeremy Avigad wrote an article entitled \emph{The Future of Mathematics}. In it, he said,~\cite{Avigad2026}
\quot{
Despite the uncertainty, there are some clear messages we can send to the next generation of mathematicians. The first is that we stand with you. There is nothing more important to us than the health and strength of the discipline, and ensuring that you can thrive.}
That sounds very comforting coming from a senior mathematician who happens to be the \emph{Dean's Chair in Logic and Philosophy of Mathematics} at Carnegie Mellon university. Not to mention that it totally flies in the face of the academic reality that students are never ensured of thriving, and that applying for jobs after getting a PhD is an intense, cutthroat competition with no mercy for those that fall through the cracks. It's common knowledge that most postdoctoral positions have hundreds of applicants, and that the hope of most mathematics PhD students will be to get a job in industry as a programmer. Good luck doing that now, given that AI is taking over. 

Those mathematicians who advocate AI seem to miss a great many things about the long-term impact of artificial intelligence, as it seems the majority of the concerns are just about the immediate issues. How will we get graduate students? How will we handle journals? How do we handle AI-generated proofs that need to be digested? \emph{Is there funding for that?}

What really concerns me is something much more broad: what are the very long-term consequences when mathematicians adopt a dangerous tool and only consider its implications within their own discipline?

The problem is, all technologies are optional, at first. We can either choose to use them or not. But if any technology gives the users of it some advantage over others, then others begin to feel pressured to use it as well. Pretty soon, people are being \emph{encouraged} to use the technology and then using it is practically a requirement. Why else would many graduate students use AI even though they don't even like using it? As the French philosopher Jacques Ellul said in his book, \emph{The Technological Society}~\cite{Ellul1964}, the individual
\quot{does not make a choice of complex, and in some way, human motives. He can decide only in favor of the technique that gives the maximum efficiency. But this is not a choice.}
For mathematics, the situation is clear. If some mathematicians start to use AI and embrace the results obtained by it, then naturally others will be pressured to use it. Professors will reserve some of their funding for LLM subscriptions, and likely encourage their students to use it. \emph{It's a great research aid}, they'll say. However, one can imagine all sorts of negative consequences of this adoption: dependence on big-tech or at least powerful computers to do any sort of math, and the intense production of new results without much care to really understand them, just to name two. Therefore, there is a \emph{great} responsibility of initial adopters to consider the wider implications of choosing to use any new technology.

This sort of critique isn't unique to AI, of course. We've become conditioned to ignore the entrenchment of new technology, because in the past many new tools have been relatively benign \emph{and} because the development of new technology is one of the prime forces of capitalism. We are tool users after all. Has any graduate student ever voiced concerns about using a pencil and a piece of paper? But AI is different.

For example, \emph{have} to use computers now, whereas it was definitely not necessary in the 1950s. However, no previous tool has been as disruptive as AI. Just like the average citizen of most countries can still buy a knife but not a hand grenade, one must consider the power of a tool and draw the line somewhere. Perhaps the disruptive power of AI is a hint that we should draw the line, and that we should reconsider our lackadaisical attitude towards new tools now that the power of these tools is moving beyond our control. Has anyone seen this much backlash against any previous technology that we've invented?

Naturally, the academic system has not wasted any time suggesting lethargic and stopgap solutions to ameliorate the impact of this rapid transformation of science. Let's fund new types of mathematics, and show that mathematics can be fun with AI! Let's show that you can prove more with AI, and get further with it, equalizing the field for people who don't have as much mental energy! Maybe we can even claim AI helps learn faster! Yes, that will keep the administrators happy for a month.

However, all of these solutions sidestep the fundamental nature of AI: that it is a system of industrial production created mainly to enrich the top 1\% elite, and its nature inevitably shifts emphasis away from the shared human journey to produce as much as possible. If we accept this technology at all, our behavior and academic systems will be shaped by this nature whether we like it or not, and we can only choose within the new constraints created by this technology.

Indeed, people who \emph{don't} want to use AI have no choice. They must use it. Even if someone prefers not use LLMs directly, they will still have to study AI-generated math. And even if by some miracle, they can avoid AI-generated math, they will be surrounded by a throng of graduate students using LLMs to assist in \emph{their} results, and get answers faster instead of asking their peers. Look at the incredible attention mathematics is getting now that LLMs are being used to solve all sorts of conjectures. Does anyone really believe we can reform mathematics to go against the invisible hand of publish or perish? We can't have our cake and eat it too.

There are also many good reasons not to use AI that go beyond its immediate effects in mathematics. It is exceptionally environmentally destructive. Anthropic in 2026 bought \$3.4 billion dollars worth of natural gas infrastructure to power their datacenters in a time when we are facing climate disaster~\cite{Chant2026}. Even though the direct energy use by mathematicians is likely to be small, by using AI, we are still reinforcing the message that it's fine to be flippant about energy use in this time, solving problems that maybe ten people will truly care about. And indirectly, mathematicians offering up their toughest and thorniest problems has garnered a lot of publicity for AI companies, which will no doubt gain them more investors and thus more power to build destructive datacenters.

And even if datacenters eventually transition to clean energy, they take enormous amounts of space, require the mining of rare earth metals, and encourage production and consumption in the developed world. One study looked at all the datacenters in the world and found that 25\% of them occured in areas of water scarcity~\cite{Rosa2026}, a figure that's likely to increase due to climate change.

Yes, all of society is environmentally unsustainable in some ways, but when a \emph{new} technology comes along that is destructive, don't we have an extra responsibility to avoid it? Especially when the technology hardly provides any real benefits to the planet, except maybe a better understanding of the distribution of prime numbers or the Navier-Stokes equations?

What right do we have to tax the natural world so far, just so we can access the nether regions of the extreme abstract that will be of interest to maybe a hundred specialists? I guess we can take solace in enriching the already elite. Thankfully, they've promised us a hypothetical utopia where every disease has a cure, everyone will live forever, and climate change will be ``solved''. Yeah, right.

\section{What should we do?}

So, what can we do? Now we come to the practical part, and I think the only practical thing to do is reject AI and LLMs completely with no exceptions. By doing so, we make a firm stance against this destructive new technology and affirm that the human journey of mathematics and of science is important. By rejecting AI, we say that it's not knowledge that we want, it's becoming knowledgeable. We say that while discovery is important, the process of discovery is not the same thing as the mere generation of new logical inferences. And we say that we're not willing to accept a technology that uses far too much of the natural world, just for the sake of knocking down some high-profile problems.

But what of the people who don't agree? Won't there be graduate students and professors who use AI in their research. What should we do about the research obtained with AI?

We should reject it completely. No doubt it's not always easy to tell whether someone did use this technology. But even having an anti-AI policy is already enough to discourage many, especially if using AI is discouraged so heavily that it becomes a social taboo. The use of LLMs should require mandatory disclosure, and all such research should be rejected. It's also difficult to catch scientists who fake data, but it's still considered academic fraud. The use of LLMs should likewise be considered academic fraud.

Of course, it's highly unlikely that all mathematics departments will consider such a policy, even if some do. Unlike faking data, which actually throws confusion into the progress of science, LLMs accelerate it. Because doesn't directly threaten progress, it is much more likely that mathematics departments will proceed much like human beings have with climate change: introduce a few new programs to ameliorate some immediate problems, meet and discuss, and basically let the deterioration continue. At the same time individuals will try their best to be the last one standing by embracing the new technology for themselves. Just as in the prisoner's dilemma, it's much more rational from a survival point of view for an individual mathematician to get ahead with AI rather than reject it, even if that rejection is the right thing to do.

Still, I believe there is great value in rejecting this technology. Professors who support organizations such as the Association for Human Mathematics can argue in their grant applications that it's important to support students who want nothing to do with AI. Databases could be created of mathematics papers that used LLMs, so that they could be avoided. The existing literature could be preserved and advanced in an AI-free environment.

Contemplating this current dilemma has reminded me greatly of the work of Henrky Skolimowski, who wrote about ecophilosophy. In his book~\cite{Skolimowski1985}, he wrote that
\quot{Traditional religion may have waned; the idea of the Messiah has not. For even at the time when the idea of church-the-redeemer (or more specifically: Jesus-the-redeemer) has lost its liturgic power, we have not stopped thinking in messianic terms (!), in terms of one saving the many. In truth, we have elevated science and technology to the role of the savior. The tenacity with which we cling to the old idea of the savior is truly amazing.}
I find this to be a very accurate assessment of how we treat progress in modern society. We treat it as a religion, and we assume dogmatically that knowledge and progress is a universal good. But that is a very dangerous viewpoint, because it blinds us to the dangers of technology that we cannot control. It is almost as if progress has become a moral imperative, which supersedes actually doing the right thing if it stands in the way of progress.

It would be easy just to hide behind the role of mathematician. Why not just say that we are here to advance mathematics, and nothing else? Yes, let's let the government regulate big tech, and let's just create some fashionable academic program to accustom people to using this new technology! But isn't this the primary disease of our society: the disease of everyone hiding behind roles? The journal editor's only concern is making sure they find a reviewer, and the legislator will say they did their job too by eventually creating some minor regulation, carefully crafted so as not to interfere with the economy in any serious way.

I don't accept this. When I studied mathematics, I valued it not just for the beautiful theory I eventually came to understand. I also valued it for the way logical thinking refined my mind, and allowed me to understand a part of the world that was greater than myself. I like to think that such knowledge is important not just for direct application, but for being a better person in the world \emph{beyond mathematics}, and a better steward to stand up for what is right: our life on this planet as a community, living as peacefully as possible with all the other organisms that exist.

This is a responsibility we all have. And hiding behind the role of a profession is an insult and offense to this responsibility and a neglect of our fundamental duty---a duty to protect our biosphere and communities. Therefore, from a personal perspective, one shouldn't base their decisions on the choices of others. One should do the right thing. When it comes to AI, the only right thing to do is reject it completely.

So, if you're a professor, the only right thing to do is create, to the best of your ability, an environment where mathematics can be done without AI. And if you're a student, consider the arguments in this paper, and if they resonate with you, reject AI. Don't buy into the meek words of the established professors who don't have anything to lose. If you find that you cannot continue your studies without being forced to interact with this abhorrent technology, then simply leave the discipline. The job prospects of mathematics students is pretty bad, and unless more established mathematicians actually stand up for a healthy environment in which to learn and grow, it seems pointless to follow them. Don't follow those who are themselves lost.

Skolimowski also said in the same book that,
\quot{Present academics, by and large, have no firm moral convictions. Living by the creed of rationality leads to the atrophy of courage in a deeper sense of the term. As they do not have it themselves, they cannot instill courage in their students. Thus we are breeding, on the campuses, a spineless generation, with no courage and no moral sense; the two are connected; and the consequences are devastating.}
Was he right? Certainly, for those that use AI and don't want to take a stance on it, he was right. But from what I've seen, some mathematicians have fought back against this intrusion into our discipline, and I think that's commendable. So, let's not let Skolimowski's statement be a universal one. Let's prove that we can step out of our narrow domain for once and actually take a serious stance against this horrific new technology.

Finally, let me leave you with the words of Henri Poincar\'e, who said~\cite{Poincar1914},
\quot{In order to obtain a result having any real value, it is not enough to grind out calculations, or to have a machine for putting things in order: it is not order only, but unexpected order, that has a value. A machine can take hold of the bare fact, but the soul of the fact will always escape it.}
I think it's a good idea to just stop with this folly that is AI.

\bibliography{../../../research/research.bib}
\bibliographystyle{plain}
~\\
\begin{center}
Note: This work was produced without AI.
\end{center}~\\
\end{document}